\documentclass[11pt,reqno]{amsart}
\usepackage[bookmarksopen,bookmarksdepth=2]{hyperref}
\usepackage{etex}
\usepackage{accents}
\usepackage{graphicx}
\usepackage{amssymb,amsmath,amsfonts,amsthm,epsfig,amscd,stmaryrd}
\usepackage{stmaryrd}
\usepackage[all,cmtip,poly]{xy}
\usepackage{a4wide}
\usepackage{color}
\usepackage{enumitem}
\RequirePackage{etex}

\renewcommand\setminus{\smallsetminus}

\newcommand{\N}{\mathbb{N}}

\usepackage{graphicx}
\usepackage{comment}

\newmuskip\pFqmuskip

\newcommand*\pFq[6][8]{
  \begingroup 
  \pFqmuskip=#1mu\relax
  \mathcode`\,=\string"8000
  \begingroup\lccode`\~=`\,
  \lowercase{\endgroup\let~}\pFqcomma
  {}_{#2}F_{#3}{\left[\genfrac..{0pt}{}{#4}{#5};#6\right]}%
  \endgroup
}
\newcommand{\pFqcomma}{\mskip\pFqmuskip}

\def\T{\mathbf{T}}

\def\Z{\mathbf{Z}}

\def\Q{\mathbf{Q}}

\def\C{\mathbf{C}}
\def\P{\mathbf{P}}

\newif\iffinalrun
\iffinalrun
\else
 \fi

\iffinalrun
  \newcommand{\need}[1]{}
  \newcommand{\mar}[1]{}
\else
  \newcommand{\need}[1]{{\tiny *** #1}}
\newcommand{\mar}[1]{\marginpar{\raggedright\tiny #1 }}\fi

\renewcommand\mathbb{\mathbf}

\numberwithin{equation}{section}

\newtheorem{theorem}[equation]{Theorem}
\newtheorem{cor}[equation]{Corollary}

\newtheorem{lemma}[equation]{Lemma}

\theoremstyle{remark}
\newtheorem{remark}[equation]{Remark}

\usepackage[bookmarksopen,bookmarksdepth=2]{hyperref}
\usepackage{tikz}

\def\C{\mathbf{C}}

\def\SL{\mathrm{SL}}

\newmuskip\pFqmuskip

\begin{document}
\title{Quantitativity in the Unbounded Denominators Conjecture
}

\author{Enoch Guo}

\begin{abstract}
    In this paper, we strengthen the qualitative statement of the Unbounded Denominators Conjecture, proven by Calegari, Dimitrov, and Tang---denominators of a noncongruence modular form are unbounded---to an explicit exponential growth rate for the denominators depending only on the Wohlfahrt level. 
\end{abstract}
\maketitle

\section{Introduction}
In \cite{UDC}, Calegari, Dimitrov, and Tang prove the unbounded denominators conjecture:

\begin{theorem}[Unbounded Denominators Conjecture]
    If $f(\tau)\in\Q\llbracket q^{1/N}\rrbracket$ is a modular form which is not modular for any congruence subgroup of $\SL_2(\Z)$, then the coefficients of $f(\tau)$ have unbounded denominators.
\end{theorem}

(Note that here and in what follows we take $q=e^{\pi i \tau}$). In tandem with Shimura's theorem \cite{Shi59}, this result supplies exactly the arithmetic criterion on the $q$-coefficients for distinguishing noncongruence forms from their congruence counterparts, which have bounded denominators. To be more precise, writing

\begin{equation}\label{noncongruence}
    f(q)=\sum_r\frac{a_r}{b_r}q^{r}\in\Q\llbracket q^{1/N}\rrbracket,
    \qquad \gcd(a_r,b_r)=1,
\end{equation}

for the $q$-expansion of a noncongruence modular form, their theorem asserts qualitatively that $\limsup_{r\to\infty}b_r=\infty$, or equivalently that the least common multiple of the denominators $\operatorname{lcm}_{r\leq X} b_r$
tends to infinity as $X\to\infty$. 

Having shown unboundedness, a subsequent question to ask is \emph{how slowly may these denominators grow?} The goal of this paper is to provide a solution to this question. Concretely, we extract from the proof of the qualitative unboundedness statement a totally explicit quantitative growth rate for these denominators of noncongruence modular forms, which we show is exponential in $X$ and depends on the Wohlfahrt level $N(f)$ of $f$ alone. It is then natural to measure the growth in terms of the rate
\[
    \Delta(f):=
    \limsup_{X\to\infty}\frac{\log \operatorname{lcm}_{r\leq X} b_r}{X}.
\]

We prove the following.

\begin{theorem}\label{thm:main}
    Let $f$ be a noncongruence modular form with rational Fourier coefficients and Wohlfahrt level $N(f)$. For every $\varepsilon>0$, there exists an explicit numerical constant $c(\varepsilon)>0$ (given in \ref{eq:constant}), depending only on $\varepsilon$, such that
    \[
        \Delta(f)> c(\varepsilon)N(f)^{-2-\varepsilon}.
    \]
    
\end{theorem}

For simplicity, we restrict our 
attention for now to rational Fourier coefficients, although our 
results extend also to forms with coefficients in any number field, in the same way as do those of \cite{UDC} (see \cite[Remark 6.3.1]{UDC} and Remark~\ref{rem:numberfields}).

The first step in the proof is a straightforward reduction to weight zero. Let
$\lambda(\tau)$ be the modular lambda function, a Hauptmodul for
$\Gamma(2)$, and $\eta(\tau)$ the Dedekind eta function, normalized
as in \cite[\S1]{UDC}. We replace the weight $k$ form $f$ in the
statement of our theorem by the weight-zero form
$f(\tau)(\lambda(\tau)/{16\eta(\tau/2)^2})^k$, which is then
algebraic over $\Q(\lambda)$, with branching only over the three punctures $\lambda=0,1,\infty$ of the modular curve $Y(2)\simeq\P^1\setminus\{0,1,\infty\}$. Since the multiplying factor and its inverse
have integral Fourier expansions, this reduction leaves
$\Delta(f)$ unchanged.

After this reduction, by Eisenstein's theorem on algebraic power series \cite[\S 11.4]{BG06}, the Fourier coefficients of $f$ are $S$-integers for some finite set of primes $S$. In this vein, our main theorem admits an interpretation as a statement concerning the $p$-adic convergence radius of noncongruence forms, which we now explain. For a prime $p$, let $R_p(f)$ denote the
$p$-adic radius of convergence of the Fourier expansion of
$f$ in the coordinate $q$ (with the usual normalization
$|p|_p=p^{-1}$). Then we have the following.

\begin{cor}\label{thm:radius}
    Let $f$ be a noncongruence modular form with rational Fourier coefficients and Wohlfahrt level $N(f)$. Then, for every $\varepsilon>0$,
    \[
        \prod_p\frac{1}{\min\{1,R_p(f)\}}
        >
        \exp\left(c(\varepsilon)N(f)^{-2-\varepsilon}\right),
    \]
    where $c(\varepsilon)>0$ is the explicit numerical constant appearing in Theorem~\ref{thm:main}.
\end{cor}

To deduce Corollary~\ref{thm:radius} from
Theorem~\ref{thm:main}, recall that by the Cauchy--Hadamard
formula, $R_p(f)^{-1}=\limsup_{r\to\infty}|a_r/b_r|_p^{1/r}$.
Since $a_r$ and $b_r$ are coprime, the $p$-adic absolute
value of $a_r/b_r$, whenever greater than $1$, is precisely
the $p$-part of its denominator. Hence
$\log^+ (R_p(f)^{-1})$ measures the exponential
growth rate of the denominators at $p$. Summing the local contributions over all primes $p$, this motivates
the definition of a height-like quantity
\[
    h_{\mathrm{rad}}(f):=\sum_p \log^+ \frac{1}{R_p(f)}=\sum_p\log\frac{1}{\min\{1,R_p(f)\}},
\]
with which we measure the extent to which the $p$-adic radii of convergence collectively fall below $1$. By $S$-integrality, the sum is finite, and since the logarithm
of the least common multiple of the denominators decomposes
as a sum of the logarithms of the maximal prime powers occurring
in them, subadditivity of the
$\limsup$ immediately gives $\Delta(f)\leq h_{\mathrm{rad}}(f)$. After applying the bound from Theorem~\ref{thm:main} and exponentiating both sides, we arrive at the statement of the corollary.

The reformulation of our result in these terms, particularly
the resemblance of $h_{\mathrm{rad}}$ to the absolute
logarithmic Weil height $h$, suggests that we might conceive
of our denominator growth problem as a function-field
analogue of Lehmer's conjecture~\cite{Leh33}, in the following sense. Recall that Lehmer's conjecture posits that the Mahler
measure $M(\alpha)$ of a nonzero algebraic number $\alpha$ which is
not a root of unity is uniformly bounded away from $1$. Since $ \log M(\alpha)=[\Q(\alpha):\Q]h(\alpha)$,
this is equivalent to an asymptotic lower bound of the form
\[
    h(\alpha)\gg\frac{1}{[\Q(\alpha):\Q]}.
\]
The parallel with our situation is particularly apparent upon observing that the product $N(f)h_{\mathrm{rad}}(f)$ is nonincreasing
under iteration of the dilation $q\mapsto q^m$, for any $m\in\mathbf N$, just as $[\Q(\alpha):\Q]h(\alpha)$ is
under taking successive roots $\alpha\mapsto\alpha^{1/m}$, while the level and the degree, respectively, become unbounded. In both settings, this scaling
behavior precludes a uniform lower bound with an exponent
better than $-1$, implying that the theoretically best possible bound for the denominators of noncongruence modular forms is likewise
\[
    h_{\mathrm{rad}}(f)\gg N(f)^{-1}.
\]
Our main theorem constitutes a partial result towards
this Lehmer-type question, establishing the exponent
$-2-\varepsilon$ in place of the conjectural $-1$.

\subsection{Outline} We now briefly outline the structure of the paper. In Section~\ref{sec:sketch}, we review the original path of Calegari, Dimitrov, and Tang to the Unbounded Denominators Conjecture, with a special attention to the steps in which we give quantitative refinements of their results, and describe all the details of our proof, reducing it to a few lemmas and computations. In Section~\ref{sec:holonomy}, we prove the requisite generalization of their arithmetic holonomy bound in our setting, which in particular is robust to handling power series with rational coefficients of a certain denominator type (whereas \cite{UDC} reduces to the integral case), and work out the explicit analytic estimates for the terms appearing in our upper bound. In Section~\ref{sec:lemmas}, following \cite[\S 4.3]{UDC} we show a certain family of functions, to which we will apply the holonomy bound, is linearly independent, and also compute the corresponding lower bound for the dimension of the family. Finally in Section~\ref{sec:proof}, we combine all these ingredients and complete the proof of Theorem~\ref{thm:main}.

\section{Structure of the proof}\label{sec:sketch}

\subsection{Review of proof of Calegari, Dimitrov, and Tang}

The proof of the Unbounded Denominators Conjecture by Calegari, Dimitrov, and Tang rests on a contradiction derived from the tension between two competing bounds on the dimension of a vector space of modular functions: an analytic upper bound obtained via an arithmetic holonomicity theorem, and an algebraic lower bound arising from a group-theoretic argument involving the congruence subgroup property.

We first recall the relevant spaces of functions as introduced in \cite[\S 4.2]{UDC}. For an even positive integer $2M$, let $\mathcal{M}_{2M}$ denote the field of congruence modular functions of level $2M$ with rational Fourier coefficients, and let $\mathcal{R}_{2M}$ denote the field generated by modular functions with bounded denominators and cusp widths dividing $2M$. Both are finite extensions of $\Q(\lambda)$ $(=\mathcal{M}_2)$, and by Shimura's theorem we have the inclusion $\mathcal{M}_{2M}\subseteq\mathcal{R}_{2M}.$ After the reduction to weight zero, the unbounded denominators conjecture amounts to showing that this inclusion is an equality for every $M$. It is the dimension of $\mathcal{R}_{2M}$ which we will concentrate on bounding.

\subsubsection{The upper bound} 
As mentioned, the upper bound on the dimension of $\mathcal{R}_{2M}$
will come from an arithmetic holonomicity bound, \cite[Theorem 2.0.1]{UDC}, which we now state in its abstract form as simply an upper bound for the dimension of a $\Q(p(x))$-vector space. Let $T(r,g)$ denote the Nevanlinna characteristic of $g$, defined to be the sum of the mean proximity and counting functions $m(r,f)$ and $N(r,f)$, respectively,
\[
    T(r,g):=
    \int_{|z|=r}\log^+|g(z)|\,d\mu_{\mathrm{Haar}}(z)+\sum_{\rho:\,0<|\rho|<r}
\operatorname{ord}_{\rho}^{-}(g)\log\frac{r}{|\rho|}
+\operatorname{ord}_{0}^{-}(g)\log r,
\]
where $\mu_{\mathrm{Haar}}$ denotes the normalized Haar
measure on the circle (note that for holomorphic $g$, which we will consider exclusively, the second term in the definition vanishes). They prove:

\begin{theorem}[{\cite[Theorem 2.0.1]{UDC}}]\label{cdt}
Consider the following data:
\begin{enumerate}
    \item[(i)] a nonconstant rational function
    $p(x)\in\Q(x)\setminus\Q$ without pole at $x=0$,

    \item[(ii)] a formal power series
    \[
        x(t)\in t+t^2\Q\llbracket t\rrbracket
    \]
    pulling back $p$ into an integral coefficients power series
    $x^*p:=p(x(t))\in\Z\llbracket t\rrbracket$ in the new
    variable $t$,

    \item[(iii)] and a holomorphic mapping
    $\varphi:\overline{D(0,1)}\to\C$ taking $\varphi(0)=0$
    with $|\varphi'(0)|>1$, and pulling back $p$ into
    a holomorphic function
    $\varphi^*p\in\mathcal{O}(\overline{D(0,1)})$
    on some neighborhood of the closed unit disc.
\end{enumerate}
Suppose the formal power series
$f_1,\ldots,f_m\in\Q\llbracket x\rrbracket$ are
$\Q(p(x))$-linearly independent and satisfy the following
integrality and analyticity properties like in (ii) and (iii):
\[
    x^*f_1,\ldots,x^*f_m\in\Z\llbracket t\rrbracket,
    \quad\text{and}\quad
    \varphi^*f_1,\ldots,\varphi^*f_m
    \in\mathcal{O}(\overline{D(0,1)}).
\]
Then $f_1,\ldots,f_m\in\Q\llbracket x\rrbracket$
are algebraic (i.e., all $f_i\in\overline{\Q(x)}$), and
\begin{equation}\label{eq:cdt-holonomy}
    m\leq e\cdot
    \frac{T(1,p\circ\varphi)}{\log|\varphi'(0)|},
\end{equation}
where $e=2.718\ldots$ is Euler's constant.
\end{theorem}

We would like to apply this theorem to bound the dimension
of $\mathcal{R}_{2M}$, so let $f_1,\ldots,f_m$ be an arbitrary
finite collection of $\Q(\lambda)$-linearly independent
modular functions chosen from the generators of
$\mathcal{R}_{2M}$. We must make suitable choices
of $p(x)$, $x(t)$, and $\varphi$ so that the hypotheses
of the theorem are satisfied. Since the cusp widths divide
$2M$, the Fourier expansions of the $f_i$ are Puiseux
series in $q$ with exponents in $\frac{1}{M}\Z$. On the
other hand, as $\lambda$ is a Hauptmodul for $\Gamma(2)$,
the $f_i$ are algebraic over $\Q(\lambda)$, with possible
branching only over $\lambda=0,1,\infty$. We therefore
introduce the coordinates
\[
    t:=q^{1/M},\qquad
    x=x(t):=\left(\frac{\lambda(\tau)}{16}\right)^{1/M},
    \qquad p(x):=x^M.
\]
The choice of $t$ will resolve the fractional powers in the
Fourier expansions, while that of $x$ will resolve the Puiseux
expansions above $\lambda=0$, thereby removing the local
monodromy there, as we explain in detail below. The normalization
by $16$ ensures that $x(t)=t+O(t^2)$, and the choice
of $p(x)=x^M$ retains the original base field
$\Q(p(x))=\Q(\lambda)$ over which we record linear
independence.

Under these choices, we first verify the integrality
condition. Since
$\lambda(\tau)/16=q-8q^2+\cdots\in\Z\llbracket q\rrbracket$,
we have $x(t)\in t+t^2\Z[1/M]\llbracket t\rrbracket$ pulling back to $x^*p=p(x(t))\in\Z\llbracket t\rrbracket,$ as desired. Next by the bounded-denominator assumption, we may multiply
each $f_i$ by some integer to clear its denominators
and by a sufficiently large power of $\lambda/16$ to clear its poles at all cusps above $\lambda=0$, so that $ x^*f_i=f_i(x(t))\in\Z\llbracket t\rrbracket$ is integral as well. These normalizations preserve linear independence over $\Q(\lambda)$.

We then verify the analyticity condition, and it is here
that holonomicity enters the picture. Each $f_i$, being
algebraic over $\Q(\lambda)$, is holonomic. As in the
proof of \cite[Proposition 3.0.1]{UDC}, a minimal-order
linear differential operator annihilating $f_i$ has
trivial local monodromy away from $\lambda=0,1,\infty$. Moreover, by the cusp-width condition, the ramification indices
divide $M$ at every cusp above $\lambda=0$, hence the
substitution $\lambda=16x^M$ removes the ramification
there. The resulting differential equations thus have
trivial local monodromy (i.e., admit full bases of
meromorphic local solutions) throughout the domain
\[
U:=\P^1\setminus
    \bigl(16^{-1/M}\mu_M\cup\{\infty\}\bigr)
    =\C\setminus16^{-1/M}\mu_M,
\]
where $\mu_M$ denotes the $M$-th roots of unity. By Cauchy's analyticity theorem for solutions of linear
differential equations with analytic coefficients and the simple connectedness of the unit disc, the pullbacks of the $f_i$ along any
holomorphic map $D(0,1)\to U$ sending zero to zero admit
single-valued meromorphic continuations, which are
holomorphic by the normalization from the previous
paragraph.

It remains to choose such a map $\varphi$ satisfying the conformal radius condition
$|\varphi'(0)|>1$. For $M\geq 2$, let $F_M:D(0,1)\to\C\setminus\mu_M$
be the universal covering map based at $F_M(0)=0$,
and set
\[
    \varphi(z):=16^{-1/M}F_M(rz),
\]
where $r$ is a parameter satisfying
$16^{1/M}/|F_M'(0)|<r<1$. The factor $16^{-1/M}$
rescales the image to $U$, while
the contraction by $r$ ensures that $\varphi$ and
the pullbacks $\varphi^*p,\varphi^*f_1,\ldots,
\varphi^*f_m$ are holomorphic on a larger disc and hence on a neighborhood of the closed
unit disc, as required. On the other
hand, $r$ must be sufficiently close to $1$ so that we still maintain the conformal size condition.

With this setup, all of the hypotheses of the arithmetic holonomy theorem are now satisfied, and we arrive at our upper bound for the dimension of $\mathcal{R}_{2M}$,
\begin{equation}\label{abstractbound}
    \dim_{\Q(\lambda)}\mathcal{R}_{2M}
    \leq
    \frac{e\,T(1,p\circ\varphi)}
    {\log|\varphi'(0)|}.
\end{equation}

To make this bound explicit in terms of $M$,
we then have to estimate the denominator and numerator in turn, drawing on the authors' study of the uniformizing map $F_M$ in
\cite[\S\S5--6]{UDC}.

For the denominator, \cite[Theorem 5.1.4]{UDC} gives
the explicit formula for the uniformization radius
of $\C\setminus\mu_M$:
\[
    |F_M'(0)|
    =
    16^{1/M}
    \frac{
        \Gamma(1+\frac{1}{2M})^2
        \Gamma(1-\frac{1}{M})
    }{
        \Gamma(1-\frac{1}{2M})^2
        \Gamma(1+\frac{1}{M})
    }.
\]
In particular, this implies the logarithmic uniformization radius is asymptotically
\[
    \log\left(16^{-1/M}|F_M'(0)|\right)
    =
    \frac{\zeta(3)}{2M^3}+O(M^{-5}),
\]
and choosing $1-r\asymp M^{-3}$ with a sufficiently small implied constant, we obtain for $\varphi'(0)$,
\begin{equation}\label{phiprime}
    \begin{aligned}
    \log|\varphi'(0)|
    &=\log\left(16^{-1/M}|F_M'(0)|\cdot r\right)\\
    &=
    \log\left(16^{-1/M}|F_M'(0)|\right)+\log r\\
    &=
    \left(\frac{\zeta(3)}{2M^3}+O(M^{-5})\right)
    +\biggl(-\overbrace{(1-r)}^{\asymp M^{-3}}+O((1-r)^2)\biggr)\asymp M^{-3}.
    \end{aligned}
\end{equation}

For the numerator, since
$p(\varphi(z))=F_M(rz)^M/16$, the mean growth
estimate of \cite[Theorem 6.0.1]{UDC} gives, after plugging in our choice of $r$, 
\[
    T(1,p\circ\varphi)
    \leq T(r,F_M^M)
    \ll \log\frac{M}{1-r}
    \ll \log M,
\]
uniformly in $M\geq 2$ and $0<r<1$. Finally, substituting these estimates into \ref{abstractbound}
yields
\begin{equation}\label{eq:cdt-upper}
    \dim_{\Q(\lambda)}\mathcal{R}_{2M}
    \ll M^3\log M,
\end{equation}
as desired.

\subsubsection{The lower bound}
On the other side, the lower bound on the dimension of $\mathcal{R}_{2M}$ comes from the extrapolation argument in \cite[\S 4]{UDC}. The starting point is that the degree of the congruence
function field is known explicitly:
\begin{equation}\label{eq:congruence-degree}
    [\mathcal{M}_{2M}:\Q(\lambda)]
    =
    \frac{(2M)^3}{12}
    \prod_{p\mid 2M}(1-p^{-2})
    >
    \frac{4}{\pi^2}M^3
\end{equation}
for $M\geq2$. So assuming (for an eventual contradiction) that $\mathcal{R}_{2N}\neq\mathcal{M}_{2N}$ for some $N$, the idea is to leverage a single hypothetical counterexample
to the Unbounded Denominators Conjecture and adjoin its prime dilates to obtain successive extensions whose relative degrees at least double.

So suppose then that $\mathcal{R}_{2N}$ contains a noncongruence
modular function $f(q)$, and let $p\nmid 2N$ be prime.
By a prime dilate of $f$ we mean $f(q^p)=f(p\tau)$, which
has cusp widths dividing $2Np$ by
\cite[Lemma 4.1.7]{UDC}, and retains bounded denominators,
so that $f(p\tau)\in\mathcal{R}_{2Np}$.
The key observation of \cite[Theorem 4.3.1]{UDC},
which relies on the congruence subgroup property of
$\SL_2(\Z[1/p])$, is that $f(p\tau)$ does not belong to
the $\mathcal{M}_{2Np}$-algebra generated by
$\mathcal{R}_{2N}$. From this the authors deduce
\cite[Theorem 4.3.2]{UDC} that
\[
    [\mathcal{R}_{2Np}:\mathcal{M}_{2Np}]
    \geq 2[\mathcal{R}_{2N}:\mathcal{M}_{2N}],
\]
whenever $[\mathcal{R}_{2N}:\mathcal{M}_{2N}]>1$. Iterating over distinct primes $p_1,\ldots,p_k$ not
dividing $2N$, and setting $P:=p_1\cdots p_k$ and
$M:=NP$, we obtain $[\mathcal{R}_{2M}:\mathcal{M}_{2M}]
    \geq 2^k$. Together with \ref{eq:congruence-degree}, this gives
the desired lower bound on the dimension,
\begin{equation}\label{eq:cdt-lower}
    \dim_{\Q(\lambda)}\mathcal{R}_{2M}
    >\frac{4}{\pi^2}M^3 2^k.
\end{equation}

\subsubsection{The contradiction}
We finish by demonstrating that the lower bound arising from our assumption $\mathcal{R}_{2N}\neq\mathcal{M}_{2N}$ is incompatible with the upper arithmetic holonomy bound. Comparing the upper bound \ref{eq:cdt-upper} with
the lower bound \ref{eq:cdt-lower} and cancelling
the factor of $M^3$ on both sides yields
\begin{equation}\label{contradiction}
    2^k\ll\log M.
\end{equation}
Taking $p_1,\ldots,p_k$ to be the first $k$ primes not
dividing $2N$, the prime number theorem in the form
$p_k\sim k\log k$ gives at once
\[
    \log M=\log NP =\log N+\sum_{i=1}^k\log p_i
    \ll_N k\log k,
\]
contradicting \ref{contradiction} for sufficiently large $k$. The key here is the happy observation that the logarithmic
uniformization radius of $\C\setminus 16^{-1/M}\mu_M$ contributes a factor of order $M^3$ to the upper bound, exactly cancelling the $M^3$ supplied by the congruence function field in the lower bound, effectively reducing the problem to showing
that the exponential growth furnished by extrapolation
exceeds the logarithmic growth of the Nevanlinna characteristic. It follows that $\mathcal{R}_{2M}=\mathcal{M}_{2M}$
for every $M$, which concludes Calegari, Dimitrov, and Tang's proof of the
Unbounded Denominators Conjecture.

\subsection{Strategy of our proof}

Our approach in this paper is to quantify the preceding
argument by allowing a prescribed rate of growth of the
denominators in the arithmetic holonomy bound. Rather
than assuming outright for a contradiction that a noncongruence modular form has bounded denominators, we determine explicitly the rate of denominator growth below which the contradiction between the upper and lower dimension bounds can still be achieved. The determined threshold then realizes a quantitative lower bound on the denominator growth for noncongruence forms.

This leads to three principal modifications to the argument, corresponding to each of the steps described above.

\subsubsection{A holonomy bound with denominators} Firstly, we replace the arithmetic holonomy theorem by a version which takes into account the growth of the denominators of the power series under consideration, which we do by relaxing the integrality hypothesis. Consider a division-nested sequence of positive integer
denominators
\[
    d(0)\mid d(1/M)\mid\cdots\mid d(n/M)\mid\cdots,
\]
and the concomitant growth parameter
\[
    \delta:=
    \limsup_{X\to\infty}\log d(X)/X.
\]
For example, given a noncongruence form as in \ref{noncongruence}, we may take
$d(X)=\operatorname{lcm}_{r\leq X}b(r)$, in which case $\delta$ is precisely the growth rate we are interested in, $\Delta(f)$. Retaining the choice of coordinate $t=q^{1/M}$,
we replace the condition that the formal pullbacks
$x^*f_i=f_i(x(t))$ have integral coefficients by the
more general condition
\[
    x^*f_1,\ldots,x^*f_m
    \in
    \sum_{i=0}^{\infty}\frac{t^i\Z}{d(i/M)}
    \subseteq\Q\llbracket t\rrbracket,
\]
so that in particular, $d(i/M)$ clears the denominators of all coefficients appearing through degree $i$ in the $t$-variable.

In Section \ref{sec:holonomy}, by applying the
dynamic box method of \cite[Appendix B]{CDT24}, which
already establishes a framework for handling such
denominator types, we establish the denominators-sensitive arithmetic holonomy bound
\begin{equation}\label{eq:sketch-holonomy}
    m\leq
    \frac{2T(p\circ\varphi)}
    {\log|\varphi'(0)|-\delta/M},
\end{equation}
conditional on the positivity of the denominator, where $\delta$ being divided by $M$ just reflects the normalization of denominator growth with respect to the Fourier exponent of $q$ rather than $t=q^{1/M}$.

Already at this stage we can anticipate, at least
asymptotically, the exponent in our quantitative lower
bound. Recall that the final contradiction in the original proof rested crucially on the cancellation of the cubic factors in the upper and lower dimension bounds, which itself was coming from the fact that the denominator term in the holonomy bound was on the order of $M^{-3}$. To preserve this cancellation in our modified bound, we analogously wish for our denominator term
$\log|\varphi'(0)|-\delta/M$ to remain positive and of
order $M^{-3}$. Since the logarithmic uniformization
radius is itself of order $M^{-3}$, this requires
controlling $\delta$ on the scale of $M^{-2}$, thereby
suggesting an exponent $-2$ for the ultimate numerical bound we can extract by quantifying the proof in \cite{UDC}.

\subsubsection{Noncongruence extrapolation}\label{extrap} Secondly, we modify the extrapolation argument. Since we no longer assume bounded denominators, we do not work with the entire field $\mathcal{R}_{2M}$. In place of it, we construct a finite-dimensional space $\mathcal{V}_{2M}$ generated by functions whose denominator growth can be controlled directly in terms of that of $f$, all the while supplying the requisite lower bound on the dimension $[\mathcal{V}_{2M}:\mathcal{M}_{2M}]\geq 2^k$ to beat the logarithmic bound for the contradiction.

While the qualitative proof need not keep track of the change in level under the weight-zero reduction, the quantitative nature
of our result requires us to do so. To account for this
possible increase in level, we take
$N=\operatorname{lcm}(12,N(f))$, where $N(f)$ denotes
the original Wohlfahrt level of $f$, so that, since
$\eta(\tau/2)^2$ is modular on $\Gamma(24)$,
the cusp widths of the weight-zero reduction divide
$2N$ by \cite[Lemma 4.1.3]{UDC}.
Note $N\leq12N(f)$, so this will not end up affecting our final lower bound in terms of $N(f)$. As in the construction of the dilates before, we choose distinct auxiliary primes $p_1,\ldots,p_k\nmid 2N,$ and set $P=\prod_{i=1}^k p_i$ and $M=NP$. However, now we explicitly provide the $2^k$ dilates, and, in analogy to \cite[Definition 2.0.4]{UDC}, consider the vector space generated by them over $\mathcal{M}_{2M}$. For each subset $S\subseteq\{1,\ldots,k\}$, put $P_S=\prod_{i\in S}p_i$ and for the empty set $P_\varnothing=1$, and then define 
\begin{align*}
    \mathcal{V}_{2M}:\!\!&=
    \operatorname{span}_{\mathcal{M}_{2M}}
    \left\{
        f(P_S\tau):
        S\subseteq\{1,\ldots,k\}
    \right\}\\
    &=
    \operatorname{span}_{\mathcal{M}_{2M}}
    \left\{
        f(\tau),f(p_1\tau),\ldots,f(p_k\tau),
        f({p_1p_2}\tau),\ldots,f({p_1\cdots p_k}\tau)
    \right\}.
\end{align*}

By making use of the nonabelian Ihara lemma established in \cite[Lemma 4.4.4]{UDC}, we show that the indicated dilates are linearly independent over $\mathcal{M}_{2M}$ and indeed form a basis. Thus $\dim_{\mathcal{M}_{2M}}\mathcal{V}_{2M}
    =2^k$. Choosing a basis $g_1,\ldots,g_{\ell}$
of $\mathcal{M}_{2M}$ over $\Q(\lambda)$ with integral $q^{1/M}$-expansions, which we recall exists by Shimura's theorem, we therefore obtain a basis for $\mathcal{V}_{2M}$ over $\Q(\lambda)$,
\begin{equation}\label{family}
    \left\{
        g_j(\tau)f(P_S\tau):
        1\leq j\leq \ell,\quad
        S\subseteq\{1,\ldots,k\}
    \right\}
\end{equation}
of cardinality
\begin{equation}\label{eq:sketch-lower}
    m
    =\ell\cdot 2^k
    >\frac{4}{\pi^2}M^3 2^k.
\end{equation}
This serves as the analogous lower bound in our argument.

\subsubsection{Choosing the threshold}\label{thresh}  Finally, let us compare the two dimension bounds. To apply the modified arithmetic holonomy bound to the linearly independent family in \ref{family}, we note that since the $g_j$ have integral Fourier expansions and dilation does not introduce any new denominators, the family indeed satisfies the division-nested denominator condition with
$d(X)=\operatorname{lcm}_{r\leq X}b(r)$ and hence $\delta=\Delta(f)$.

Combining \ref{eq:sketch-holonomy} with
\ref{eq:sketch-lower}, provided positivity of the denominator, we have
\[
    \frac{4}{\pi^2}M^3 2^k
    < m \leq
    \frac{2T(p\circ\varphi_M)}
    {\log|\varphi_M'(0)|-\Delta(f)/M}.
\]
Recall our goal now is to choose sufficiently many auxiliary primes and determine a threshold for $\Delta(f)$ below which the lower bound exceeds the upper bound and we still get the desired contradiction. Rearranging for $\Delta(f)$, factoring out $M^{-2}$, and substituting our numerical estimates, we obtain our first glimpse of such a lower bound on $\Delta(f)$,
\begin{equation}\label{eq:sketch-comparison}
    \begin{aligned}
        \Delta(f)&\geq\frac{1}{M^2}
    \left(
        M^3\log|\varphi_M'(0)|
        -
        \frac{\pi^2}{2}
        \frac{T(p\circ\varphi_M)}{2^k}
    \right)\\&\geq\frac{1}{M^2}
    \left(
        \frac{\zeta(3)}{4}
        -
        2\pi^2 C\frac{\log(2M)}{2^k}
    \right).
    \end{aligned}
\end{equation}
(Note that if the denominator term of the holonomy
bound is nonpositive, i.e. $\Delta(f)/M\geq\log|\varphi_M'(0)|$, the above inequality is trivial).

What remains is to pick our sufficiently many
auxiliary primes accordingly so as to render the second term in parentheses negligible relative to the first, whilst keeping their product $P$, and hence the level $2M=2NP$, sufficiently small. Here we diverge again from the qualitative proof strategy. While an asymptotic application of the prime number
theorem suffices to establish the existence of such
a cutoff, the numerical form of our theorem requires
us to determine it explicitly in terms of $N$, for example, requiring that
\[
    2^k\geq\frac{16\pi^2 C}{\zeta(3)}\log(2NP),
\]
so that the second term in parentheses in
\ref{eq:sketch-comparison} consumes at most half
of the first, leaving us with
\[
    \Delta(f)\geq\frac{1}{M^2}\cdot\frac{\zeta(3)}{8}
    =\frac{\zeta(3)}{8N^2P^2}.
\]
We see from the above inequality that the last step is to keep the product $P$ small in terms of $N$; more specifically we need a bound of the form $P^2\ll_\varepsilon N^\varepsilon$ with an explicit implied constant. We achieve this by using classical estimates for Chebyshev's
function $\vartheta(x)$, ultimately arriving at
\[
    \Delta(f)\geq c(\varepsilon)N(f)^{-2-\varepsilon}
\]
with an entirely numerical constant $c(\varepsilon)>0$.

\medskip

The above discussion reduces the proof of Theorem~\ref{thm:main}
to three ingredients: an arithmetic holonomy bound
sensitive to denominator growth, explicit estimates
for the analytic quantities entering this bound,
and the linear independence of the family of prime
dilates. We establish the first two in
Section~\ref{sec:holonomy} and the third in
Section~\ref{sec:lemmas}. The effective choice
of auxiliary primes and the computation of the
constant $c(\varepsilon)$ are carried out in
Section~\ref{sec:proof}.

\section{A denominators-sensitive holonomy bound}\label{sec:holonomy}
\subsection{A dynamic box principle}
In this section, we generalize the arithmetic holonomy bound
of \cite[Theorem 2.0.1]{UDC}. Specifically, we allow for power series with coefficients lying in nested lattices
$\frac{1}{d(i/M)}\Z$, whereas they reduce to the case of integral coefficients. It is based on the dynamic
box method developed by Calegari, Dimitrov, and Tang in \cite[Appendix B]{CDT24}, which already gives the framework for proving holonomy bounds sensitive to denominators of prescribed
types, and in fact follows from a more general theorem in a more recent exposition by Dimitrov \cite{Dim26}. The adaptation to our case is completely formal,
but for completeness we provide a proof.

\begin{theorem}\label{lem:hol}
Consider the data (i), (ii), and (iii) as in
\ref{cdt}, together with the following
additional datum:
\begin{enumerate}
    \item[(iv)] a positive integer $M$ and a division-nested
    sequence of positive integers
    \[
         d(0)\mid d(1/M)\mid\cdots\mid d(n/M)\mid\cdots,
    \]
    with denominator growth parameter
    \[
        \delta:=\limsup_{X\to\infty}\frac{\log d(X)}{X},
        \qquad X\in\frac{1}{M}\Z_{\geq 0}.
    \]
\end{enumerate}
Suppose the formal power series
$f_1,\ldots,f_m\in\Q\llbracket x\rrbracket$ are
$\Q(p(x))$-linearly independent and satisfy the following
denominator and analyticity properties:
\[
    x^*f_1,\ldots,x^*f_m
    \in\sum_{i=0}^{\infty}\frac{1}{d(i/M)}\Z\,t^i,
    \quad\text{and}\quad
    \varphi^*f_1,\ldots,\varphi^*f_m
    \in\mathcal{O}(\overline{D(0,1)}).
\]
Then, conditional on $\log|\varphi'(0)|>\delta/M$, 
\begin{equation}\label{eq:modified-holonomy}
    m\leq 
    \frac{2T(1,p\circ\varphi)}
    {\log|\varphi'(0)|-\delta/M}.
\end{equation}
\end{theorem}

\begin{proof}
We follow \cite[Appendix B]{CDT24} and \cite[\S 3]{Dim26} adapted to our denominator condition. The proof is split into three steps.

\medskip
\noindent\textit{The evaluation module and vanishing filtration jumps.}
For a positive integer $D$, consider the free
$\Z$-module of rank $mD$, $ E_D:=\Z[Y]_{\deg<D}^{\oplus m}$,
and the evaluation map
\[
    \psi_D:E_D\hookrightarrow\Q\llbracket x\rrbracket,
    \qquad
    (Q_1,\ldots,Q_m)\longmapsto
    \sum_{i=1}^m Q_i(p(x))f_i(x),
\]
which is injective by the assumed
$\Q(p(x))$-linear independence of the $f_i$.
The evaluation module inherits a filtration
$E_D^{(n)}:=\psi_D^{-1}(x^n\Q\llbracket x\rrbracket)$
from the natural order of vanishing filtration on
$\Q\llbracket x\rrbracket$.
The above injection induces injections on the
associated graded pieces
\[
    \psi_D^{(n)}:
    E_D^{(n)}/E_D^{(n+1)}
    \hookrightarrow\mathrm{gr}^n\Q\llbracket x\rrbracket,
\]
and since each graded piece of $\Q\llbracket x\rrbracket$
is one-dimensional over $\Q$, it follows that
\[
    r_D^{(n)}:=
    \dim_\Q\left(\left(
    {E_D^{(n)}\otimes_\Z\Q}\right)/
         \left({E_D^{(n+1)}\otimes_\Z\Q}
    \right)\right)\in\{0,1\}
\]
and that
\[
    \sum_{n=0}^\infty r_D^{(n)}
    =\dim_\Q(E_D\otimes_\Z\Q)=mD.
\]
Thus there are exactly $mD$ possible values $0\leq u(1)<u(2)<\cdots<u(mD)$
for the vanishing order of a nonzero auxiliary function
in $\psi_D(E_D)$, and we call these values the vanishing
filtration jumps.

\medskip
\noindent\textit{The dynamic box.}
For another positive integer $H$, consider the dynamic box
\[
    E_D([0,H)):=
    \left\{
    \sum_{i=1}^m Q_i(p(x))f_i(x):
    Q_i\in\Z[Y]_{\deg<D},\
    \text{coefficients in }[0,H)
    \right\}
\]
and consider also the difference set
\[E_D((-H,H)):=
    E_D([0,H))-E_D([0,H)),\]
    which is defined identically as the dynamic box except with coefficients in $(-H,H)$ rather than $[0,H)$. The linear independence assumption again implies that
the cardinality of the dynamic box is
$H^{mD}=\#E_D([0,H))$ for all $H\in\N$.

The idea of the proof is to bound the number of possibilities for
each Taylor coefficient of $x^*F$, as $F$ ranges over
the dynamic box $E_D([0,H))$, upon fixing all its
lower-degree coefficients.
If two auxiliary functions $F,G\in E_D([0,H))$
have pullbacks first differing at degree $k$, then
$F-G$ has vanishing order $k$, using the fact that $x(t)=t+O(t^2)$
preserves vanishing orders and leading coefficients.
Thus only at the vanishing filtration jumps $u(n)$
can the corresponding Taylor coefficient of $x^*F$ actually
admit more than one possible value.

Then for each $n$, let $\gamma_n$ be a uniform upper bound
on the number of possible $t^{u(n)}$-coefficients among
auxiliary functions whose pullbacks agree in all
coefficients of degree less than $u(n)$. At every index other than a vanishing filtration jump,
the lower-degree coefficients uniquely determine the
next coefficient. Thus there are at most
$\gamma_1\cdots\gamma_j$ possible Taylor expansions
through degree $u(j)$. Moreover, the coefficients
through degree $u(mD)$ uniquely determine the entire
auxiliary function, since otherwise the difference
of two distinct auxiliary functions would vanish to
order strictly greater than the last filtration jump.
Hence by induction
\[
    \#E_D([0,H))\leq\prod_{n=1}^{mD}\gamma_n.
\]

Since $p(x(t))\in\Z\llbracket t\rrbracket$ and $d$
is division-nested, every auxiliary function $F$ satisfies $ F(x(t))\in
    \sum_{j=0}^\infty{d(j/M)}^{-1}\Z\,t^j.$
In particular, the $t^{u(n)}$-coefficient of every
auxiliary function pulled back by $x(t)$ belongs
to the lattice $\frac{1}{d(u(n)/M)}\Z$. Suppose next that we have leading-order coefficient bounds
$|c|\leq A_n$ for all
\[
    cx^{u(n)}+O(x^{u(n)+1})
    \in\psi_D(E_D^{(u(n))})\cap E_D((-H,H)).
\]
As the difference of two auxiliary functions with
identical preceding coefficients belongs to this
intersection, their $t^{u(n)}$-coefficients differ
by an element of
$[-A_n,A_n]$. Since a real interval of length
$\ell$ contains at most $1+\ell d(u(n)/M)$ points of
the lattice $\frac{1}{d(u(n)/M)}\Z$, we may take $\gamma_n=1+2d(u(n)/M)A_n,$
yielding the inequality
\begin{equation}\label{eq:dynamic-box}
    H^{mD}=\#E_D([0,H))
    \leq\prod_{n=1}^{mD}
    \left(1+2d(u(n)/M)A_n\right).
\end{equation}

\medskip\noindent\textit{Diophantine analysis of the lowest-order coefficient.}
To obtain the requisite upper bounds $A_n$, we use
Jensen's formula to bound the leading coefficient of
an auxiliary function in terms of the growth of its
analytic pullback. For
\[
    F-G=cx^{u(n)}+O(x^{u(n)+1})
    \in\psi_D(E_D^{(u(n))})\cap E_D((-H,H)),
\]
with $c\neq0$, the holomorphic function
\[
    V(z):=\varphi^*F-\varphi^*G
    =c\varphi'(0)^{u(n)}z^{u(n)}
    +O(z^{u(n)+1})
\]
has, by construction, the representation $V(z)=\sum_{i=1}^m Q_i(p\circ\varphi)\varphi^*f_i,$
where the $Q_i$ have degree less than $D$ and
coefficients of absolute value less than $H$.
Let $B\geq1$ be a common upper bound for
$|\varphi^*f_i|$ on $\T$. By the triangle inequality, for $z\in \T$, we have
\[
    |V(z)|\leq mDHB\max\{1,|p\circ\varphi(z)|\}^D.
\]
Applying Jensen's formula to $V(z)/z^{u(n)}$,
which is holomorphic with constant coefficient
$c\varphi'(0)^{u(n)}$, we obtain
\[
\begin{aligned}
    \log|c\varphi'(0)^{u(n)}|
    &\leq\int_{\T}\log|V(z)|\,d\mu_{\mathrm{Haar}}\\
    &\leq D\int_{\T}\log^+|p\circ\varphi|\,
    d\mu_{\mathrm{Haar}}+\log(mDHB)\\
    &=DT(1,p\circ\varphi)+\log(mDHB).
\end{aligned}
\]
Rearranging and exponentiating, we obtain the
requisite leading-order coefficient bound
\[
    |c|\leq
    \frac{mDHB\,e^{DT(1,p\circ\varphi)}}
    {|\varphi'(0)|^{u(n)}}=:A_n.
\]
Substituting this choice of $A_n$ into
\ref{eq:dynamic-box}, dividing both sides by $H^{mD}$, and letting $H\to\infty$ with $D$ fixed gives
\[
    1\leq
    \prod_{n=1}^{mD}
    \left(
        \frac{1}{H}+
        \frac{2mDB\,d(u(n)/M)}
        {|\varphi'(0)|^{u(n)}}
        e^{DT(1,p\circ\varphi)}
    \right)\overset{H\to\infty}{\longrightarrow}(2mDB)^{mD}e^{mD^2T(1,p\circ\varphi)}
    \prod_{n=1}^{mD}
    \frac{d(u(n)/M)}{|\varphi'(0)|^{u(n)}}.
\]
Taking logarithms of both sides and rearranging, we get
\[
\begin{aligned}
    \sum_{n=1}^{mD}
    \left(
        u(n)\log|\varphi'(0)|
        -\log d(u(n)/M)
    \right)
    &\leq mD^2T(1,p\circ\varphi)
    +mD\log(2mDB)\\
    &=mD^2T(1,p\circ\varphi)+O(D\log D).
\end{aligned}
\]

Now, by the definition of $\delta$, for every
$\varepsilon>0$ we have $\log d(j/M)
    \leq\left({\delta}/{M}+\varepsilon\right)j
    +O_\varepsilon(1).$
Consequently, substituting into the previous inequality gives
\[
    \left(
        \log|\varphi'(0)|-\frac{\delta}{M}
        -\varepsilon
    \right)
    \sum_{n=1}^{mD}u(n)
    \leq mD^2T(1,p\circ\varphi)
    +O_\varepsilon(D\log D).
\]
We can take $\varepsilon$ sufficiently small so that
$\log|\varphi'(0)|-\delta/M-\varepsilon>0$, and then using $ \sum_{n=1}^{mD}u(n)
    \geq\sum_{j=0}^{mD-1}j
    =\binom{mD}{2}$ and dividing both sides by $mD^2$ we obtain
\[
    \left(\frac{m}{2}-\frac{1}{2D}\right)
    \left(
        \log|\varphi'(0)|-\frac{\delta}{M}
        -\varepsilon
    \right)
    \leq T(1,p\circ\varphi)
    +O_\varepsilon\left(\frac{\log D}{D}\right).
\]

Finally, letting first $D\to\infty$ and then $\varepsilon\to0$ succesfully proves the theorem.
\end{proof}

\subsection{Explicit numerical estimates}

Having established this generalized bound, we again turn to the task of computing the quantities entering the holonomy bound of Lemma~\ref{lem:hol}, namely the logarithmic uniformization radius $\log |\varphi'(0)|$ and the Nevanlinna characteristic $T(1,p\circ \varphi_M)$, except now we must make them numerical. Only a few small changes need to be incorporated into \cite{UDC}'s original estimates, which we now describe.

\subsubsection{The uniformization radius.}
For the uniformization radius in the denominator, by positivity of the asymptotic terms we may simply truncate the exact computation of \cite[Theorem 5.1.4]{UDC} to $ \log\left(16^{-1/M}|F_M'(0)|\right)
    \geq{\zeta(3)}/{2M^3}.$
Then looking back to \ref{phiprime}, an especially convenient
choice for the contraction radius clearly satisfying
$1-r\asymp M^{-3}$ is
$r:=r_M=\exp(-a/M^3)$ for any fixed
$0<a<\zeta(3)/2$. For even further convenience, we fix here once and for all our choice $a=\zeta(3)/4$, i.e. $r_M:=\exp\left(-{\zeta(3)}/{4M^3}\right)$. 
Plugging our choice into \ref{phiprime}, this leads to the numerical lower
bound \[\log|\varphi_M'(0)|
    \geq\frac{\zeta(3)}{4M^3}.\]

\subsubsection{The Nevanlinna characteristic.}
For the mean-growth estimate of the numerator, citing
\cite[Theorem 6.0.1]{UDC} verbatim with our choice of $r_M$ already yields some
effectively computable absolute implicit constant
$C_{\mathrm{implicit}}$ such that
\begin{equation}\label{implicit}
    T(p\circ\varphi_M)
    \leq C_{\mathrm{implicit}}\log\frac{M}{1-r_M}\leq 4C_{\mathrm{implicit}}\log(2M),
\end{equation}
which would suffice for an asymptotic form of our main
theorem. They accomplish this by first showing
a supremum bound on $\log|F_M|$ in
\cite[Lemma 5.2.18]{UDC}, and then applying the lemma
on the logarithmic derivative. However, since our aim
is to obtain a numerical value for $c(\varepsilon)$,
we require an explicit admissible value of the implicit
constant. To this end, instead of tracking the constant
through their proof, we appeal more straightforwardly to
the sharp version of Schottky's theorem proved by Kraus and Roth~\cite[Theorem 1.10]{KR16}. Since
$F_M(0)=0$, this estimate yields a replacement for the preliminary supremum estimate in \cite[Lemma 5.2.18]{UDC}, 
\[
    \log^+|F_M(z)|
    \leq
    \frac{2\gamma_M|z|}{1-|z|}\leq \frac{8|z|}{1-|z|},
\]
where $\gamma_M=
    {
        1/\lambda_{\C\setminus\mu_M}(e^{\pi i/M})
    }$
and $\lambda_{\C\setminus\mu_M}$ denotes the density
of the hyperbolic metric of curvature $-1$.
The second inequality holds because in particular, by \cite[Theorem 1.2]{KR16},
we have $\gamma_M\leq\gamma_2=3.52993\dots<4$ for every $M\geq2$. Combining this with the explicit logarithmic derivative
lemma \cite[Lemma 6.1.7]{UDC} and mirroring the computations in \cite[\S 6.2]{UDC}, we can recover the Nevanlinna characteristic upper bound \ref{implicit} with a smaller and entirely numerical absolute constant $C$ in place of $C_{\mathrm{implicit}}$.

Following the notation of \cite[\S6.1]{UDC}, recall the mean proximity function $m(r,g)$ defined earlier. The explicit lemma on the logarithmic derivative
\cite[Lemma 6.1.7, (6.1.8)]{UDC} gives
\[
    m\left(r,\frac{g'}{g}\right)
    \leq
    \log^+\left(\frac{m(R,g)}{r}\frac{R}{R-r}\right)
    +\log2+\frac1e
\]
for $g$ nowhere vanishing and holomorphic on a
neighborhood of the closed disc of radius $R$,
with $g(0)=1$ and $0<r<R$. Put $g_j:=1-F_M^j$ for $j=1,M$. These functions satisfy
the hypotheses of the lemma since $F_M$ omits $\mu_M$.
Taking $R=(1+r)/2$ as in
\cite[Corollary 6.2.9]{UDC}, we first estimate the
proximity functions $m(R,g_j)$ of the $g_j$. Since
\[
    \log^+|g_j(z)|
    =\log^+|1-F_M(z)^j|
    \leq\log2+j\log^+|F_M(z)|,
\]
the inequality following from triangle inequality and taking logarithms, integrating over $|z|=R$ and applying the Kraus--Roth supremum
estimate yields
\[
    m(R,g_j)
    \leq\log2+jT(R,F_M)
    \leq\log2+\frac{8jR}{1-R}
    \leq\frac{17j}{1-r}.
\]
Thus, for $r\geq1/2$, which is certainly satisfied by our choice of $r_M$, using
$R/(r(R-r))\leq4/(1-r)$ in the logarithmic derivative
lemma we obtain
\begin{equation}\label{eq:logder}
    m\left(r,\frac{g_j'}{g_j}\right)
    \leq\log\frac{136j}{(1-r)^2}+\frac1e.
\end{equation}

Now the focal point in \cite[\S6.2]{UDC} is that
the characteristic of $F_M$ can be controlled by
these two logarithmic derivatives. Indeed, by
\cite[(6.2.3) and (6.2.7)]{UDC}, we have
\[
    MT(r,F_M)
    \leq m\left(r,\frac{F_M^M}{F_M^M-1}\right)
    +2\log2,
    \qquad
    \frac{F_M^M}{F_M^M-1}
    =\frac{g_M'}{Mg_M}\frac{F_M}{F_M'}.
\]
Using $m(r,ab)\leq m(r,a)+m(r,b)$ and the inequality
established in the proof of
\cite[Corollary 6.2.11]{UDC},
\[
    m\left(r,\frac{F_M}{F_M'}\right)
    \leq T(r,F_M)+m\left(r,\frac{g_1'}{g_1}\right)
    +\log2,
\]
we consequently get
\[
    (M-1)T(r,F_M)
    \leq m\left(r,\frac{g_M'}{g_M}\right)
    +m\left(r,\frac{g_1'}{g_1}\right)+3\log2.
\]
Substituting \ref{eq:logder} for $j=1,M$ and using
$T(r,F_M^M)=MT(r,F_M)$, we obtain
\[
    T(r,F_M^M)
    \leq\frac{M}{M-1}
    \left(
        \log M+4\log\frac1{1-r}
        +2\log136+\frac2e+3\log2
    \right).
\]
Since $M/(M-1)\leq2$ and
$\log(M/(1-r))\geq\log4$ for $M\geq2$ and $r\geq1/2$,
we may absorb the constant terms into the logarithmic
term to obtain
\[
    T(r,F_M^M)
    \leq
    \underbrace{\left(
        8+\frac{4\log136+4/e+6\log2}{\log4}
    \right)}_{<27}
    \log\frac{M}{1-r}.
\]
Lastly, since $p\circ\varphi_M=F_M(r_Mz)^M/16$
and our choice of $r_M$ satisfies
$1-r_M\geq\zeta(3)/(8M^3)$ (by the elementary estimate $1-e^{-x}\geq x/2$ for $0\leq x\leq 1$), we arrive at the numerical
version of \ref{implicit},
\begin{equation}\label{eq:mean}
    T(1,p\circ\varphi_M)
    \leq T(r_M,F_M^M)
    \leq C\log\frac{M}{1-r_M}
    \leq4C\log(2M),
\end{equation}
with the explicit absolute constant $C=27$.

\section{Extrapolation and the lower bound}\label{sec:lemmas}

Following our discussion in \ref{extrap}, all that is left to make our lower bound on the dimension of $\mathcal{V}_{2M}$ rigorous is to show linear independence of the dilates and hence the family \ref{family}. The only
group-theoretic input we will need is an immediate consequence of their nonabelian version of Ihara's lemma 
\cite[Lemma 4.4.4]{UDC}.

\begin{lemma}\label{lem:independence}
    Let $f$ be a noncongruence modular function whose
    cusp widths divide $2N$, let
    $p_1,\ldots,p_k\nmid 2N$ be distinct primes, and put
    $M=Np_1\cdots p_k$. Then the $2^k$ functions
    \[
        f(P_S\tau),\qquad S\subseteq\{1,\ldots,k\},
    \]
    are linearly independent over $\mathcal{M}_{2M}$.
\end{lemma}

\begin{proof}
    Put $M_j=Np_1\cdots p_j$ and write
    \[
        V_j=\{f(P_S\tau):S\subseteq\{1,\ldots,j\}\}.
    \]
    By repeated application of
    \cite[Lemma 4.1.7]{UDC}, the cusp widths of every
    member of $V_j$ divide $2M_j$. As in the construction
    of \cite[Lemma 4.2.3]{UDC}, intersecting their
    stabilizers with $\langle-I,\Gamma(2M_j)\rangle$
    and taking the normal core in $\SL_2(\Z)$ yields,
    by \cite[Lemmas 4.1.3--4.1.4]{UDC}, a finite-index
    normal subgroup
    $G_j\subseteq\langle-I,\Gamma(2M_j)\rangle$
    containing $-I$, of Wohlfahrt level exactly $2M_j$,
    fixing every member of $V_j$. Put
    \[
        H_j=\langle-I,\Gamma(2M_j)\rangle/G_j,
    \]
    and let $\pi_j$ denote the natural projection.

    We claim by induction on $j$ that for each subset
    $S\subseteq\{1,\ldots,j\}$ there exists
    $\gamma_S\in\Gamma(2M_j)$ such that $f(P_{S'}\gamma_S\tau)=f(P_{S'}\tau)$ for all $S'\neq S$, but $f(P_S\gamma_S\tau)\neq f(P_S\tau)$.
    For $j=0$ this follows from the noncongruence of $f$. For the inductive step, put $p=p_{j+1}$ and,
    following \cite[Notation 4.1.5]{UDC}, let
    \[
        A=\begin{pmatrix}p&0\\0&1\end{pmatrix}.
    \]
    Restricting the surjection of
    \cite[Lemma 4.4.4]{UDC} to the kernel of reduction
    modulo $p$ gives a surjection
    \[
        \Gamma(2M_{j+1})\twoheadrightarrow H_j\times H_j,
        \qquad
        \gamma\longmapsto
        \bigl(\pi_j(\gamma),\pi_j(A\gamma A^{-1})\bigr).
    \]
    Now
    \[
    V_{j+1}=V_j\cup
    \{f(pP_S\tau):S\subseteq\{1,\ldots,j\}\}.
\]
    
    For each $S\subseteq\{1,\ldots,j\}$, the above
    surjection allows us to lift $(\pi_j(\gamma_S),1)$
    and $(1,\pi_j(\gamma_S))$ to elements
    $\gamma_S',\gamma_S''\in\Gamma(2M_{j+1})$,
    respectively. Since
    \[
    f(pP_T\gamma\tau)
    =f(P_T(A\gamma A^{-1})p\tau),
\]
    the element $\gamma_S'$ fixes all the functions
    in $V_{j+1}$ except $f(P_S\tau)$, while
    $\gamma_S''$ fixes all of them except
    $f(pP_S\tau)=f(P_{S\cup\{j+1\}}\tau)$.
    Both exceptional functions are acted on nontrivially
    by their respective elements. This completes the
    induction.

    Now suppose that there is a linear combination
    \[
        \sum_{S\subseteq\{1,\ldots,k\}}
        c_S(\tau)f(P_S\tau)=0,
        \qquad c_S\in\mathcal{M}_{2M}.
    \]
    For any $S$, applying $\gamma_S\in\Gamma(2M)$
    given by the claim and subtracting the original
    relation, we obtain
    \[
        c_S(\tau)
        \bigl(f(P_S\gamma_S\tau)-f(P_S\tau)\bigr)=0,
    \]
    since the coefficients $c_S$ are invariant under
    $\Gamma(2M)$. By construction the second factor
    is not identically zero, whence $c_S=0$ for every
    $S$, proving the desired linear independence.
\end{proof}

Thus the family \ref{family} is linearly independent
over $\Q(\lambda)$ and, by \ref{eq:congruence-degree},
has cardinality
\begin{equation}\label{eq:lower}
    m=\dim_{\Q(\lambda)}\mathcal{V}_{2M}
    =[\mathcal{M}_{2M}:\Q(\lambda)]\,2^k
    >\frac{4}{\pi^2}M^3 2^k,
\end{equation}
as desired.

\section{Proof of Theorem~\ref{thm:main}}\label{sec:proof}
It therefore suffices to choose distinct primes
$p_1,\ldots,p_k$ not dividing $2N$, with product
$P=\prod_{i=1}^k p_i$, satisfying
\[
    \mathrm{(I)}\quad
    2^k\geq\frac{16\pi^2C}{\zeta(3)}\log(2NP),
    \qquad
    \mathrm{(II)}\quad
    P^2\leq b(\varepsilon)N^\varepsilon,
\]
for some explicit constant $b(\varepsilon)>0$.

Set
\begin{equation}\label{eq:choice-x}
    x:=\max\{256,4\log(2N)\},\qquad
    k:=\left\lceil
        \log_2\left(\frac{16\pi^2C}{\zeta(3)}x\right)
    \right\rceil.
\end{equation}
We first establish the existence of $k$ admissible primes
not exceeding $x$. Since $\pi^2<10$ and $\zeta(3)>9/8$,
we have
\[
    \frac{16\pi^2C}{\zeta(3)}
    <3840<2^{12},
\]
whence $k<13+\log_2 x$. By monotonicity of
$(\log x)/\sqrt{x}$ and $(\log x)^2/\sqrt{x}$
for $x\geq e^4$, and since $x\geq256$, we obtain
\begin{equation}\label{eq:prime-product}
    \frac{k\log x}{\sqrt{x}}
    <\frac{(13+\log_2 x)\log x}{\sqrt{x}}
    \leq\frac{21\log256}{16}<8.
\end{equation}
In particular, $k\log x<8\sqrt{x}\leq x/2$.

By the classical estimate of Rosser and Schoenfeld
\cite[(3.16)]{RS62}, the Chebyshev function satisfies
\[
    \vartheta(x):=\sum_{p\leq x}\log p
    >x\left(1-\frac{1}{\log x}\right),
    \qquad x\geq41.
\]
As $\log(2N)\leq x/4$ and $\log x>4$, it follows that
\begin{align*}
    \sum_{\substack{p\leq x\\p\nmid 2N}}\log p
    &\geq\vartheta(x)-\log(2N)>x\left(1-\frac{1}{\log x}\right)-\log(2N)>\frac{x}{2}>k\log x.
\end{align*}
Since each summand is at most $\log x$, there are at
least $k$ admissible primes not exceeding $x$.
Choose any $k$ such primes and denote their product by $P$.

To verify \textup{(I)}, note that $P\leq x^k$, so that
\[
    \log(2NP)
    \leq\log(2N)+k\log x
    <\frac{3x}{4}<x.
\]
Thus, by \ref{eq:choice-x},
\[
    2^k\geq\frac{16\pi^2C}{\zeta(3)}x
    >\frac{16\pi^2C}{\zeta(3)}\log(2NP).
\]
Substituting into \ref{eq:sketch-comparison}, with $M=NP$,
we obtain $\Delta(f)>{\zeta(3)}/{8N^2P^2}.$

For \textup{(II)}, the estimate \ref{eq:prime-product}
gives
\[
    2\log P\leq2k\log x
    <16\sqrt{x}
    =\max\{256,32\sqrt{\log(2N)}\}.
\]
By the elementary inequality $2ab\leq a^2+b^2$, for
every $\varepsilon>0$ we have
\[
    32\sqrt{\log(2N)}
    \leq\varepsilon\log(2N)+\frac{256}{\varepsilon}.
\]
Consequently,
\[
    2\log P
    \leq\varepsilon\log(2N)
    +256\max\{1,\varepsilon^{-1}\},
\]
and hence
\[
    P^2\leq b(\varepsilon)N^\varepsilon,
    \qquad
    b(\varepsilon):=
    2^\varepsilon
    \exp\left(256\max\{1,\varepsilon^{-1}\}\right).
\]

Finally, combining the lower bound on $\Delta(f)$ with
\textup{(II)} and recalling that
$N=\operatorname{lcm}(12,N(f))\leq12N(f)$, we conclude that
\[
    \Delta(f)>
    \frac{\zeta(3)}{8b(\varepsilon)}N^{-2-\varepsilon}
    \geq c(\varepsilon)N(f)^{-2-\varepsilon},
\]
where
\begin{equation}\label{eq:constant}
    c(\varepsilon):=
    \frac{\zeta(3)}{1152\cdot24^\varepsilon}
    \exp\left(-256\max\{1,\varepsilon^{-1}\}\right).
\end{equation}
This completes the proof of Theorem~\ref{thm:main}.
\hfill\qed

\begin{remark}[Generalization to number fields]
\label{rem:numberfields}
    As in \cite[Remarks 6.3.1--6.3.2]{UDC}, the
    restriction to rational Fourier coefficients
    is inessential. For a modular form with Fourier
    coefficients $a_r\in K$, where $K$ is a number
    field with ring of integers $\mathcal{O}_K$,
    define
    \[
        d_K(X):=\min\left\{
            d\in\Z_{>0}:
            da_r\in\mathcal{O}_K
            \text{ for all }r\leq X
        \right\},
    \]
    and put
    \[
        \Delta_K(f):=
        \limsup_{X\to\infty}\frac{\log d_K(X)}{X}.
    \]
    We claim that Theorem~\ref{thm:main} holds for
    $\Delta_K(f)$ with the same constant
    $c(\varepsilon)$, independently of $K$. Indeed, following the trace argument of
    \cite[Remark 6.3.2]{UDC}, after reduction to
    weight zero, choose an integral basis
    $\alpha_1,\ldots,\alpha_d$ of $\mathcal{O}_K$
    and consider the modular functions
    \[
        f_i=\operatorname{Tr}_{K/\Q}(\alpha_i f),
        \qquad 1\leq i\leq d,
    \]
    where the trace is taken coefficientwise.
    By nondegeneracy of the trace pairing, $f$ is a
    $K$-linear combination of the $f_i$, so at least
    one $f_i$ must be noncongruence. Moreover, the
    Galois action preserves the ramification indices
    of the underlying covers of $Y(2)$ at the cusps,
    so each $f_i$ still has cusp widths dividing $2N$. Since $d_K(X)$ clears the denominators of the
    coefficients of every $f_i$ through Fourier
    exponent $X$, we have
    $\Delta(f_i)\leq\Delta_K(f)$. Applying the
    preceding argument with the same $N$ to a
    noncongruence $f_i$ therefore gives
    \[
        \Delta_K(f)\geq\Delta(f_i)>
        c(\varepsilon)N(f)^{-2-\varepsilon},
    \]
    as desired.
\end{remark}

\section{Acknowledgments}
The author would like to express his gratitude to his mentor, Professor Vesselin Dimitrov, for suggesting this problem and for many helpful conversations, without which this project would not have been possible.
\bibliographystyle{amsalpha}
\bibliography{references}
\end{document}